\documentclass[11pt,a4paper]{article}
\usepackage[margin=22mm,top=21mm,bottom=23mm]{geometry}
\usepackage[T1]{fontenc}
\usepackage{lmodern,amsmath,amssymb,amsthm,microtype}
\usepackage[space]{cite}
\usepackage[hidelinks,bookmarks=false]{hyperref}
\hypersetup{pdftitle={Optimal Last-Iterate Rates for Strongly Convex Stochastic Gradient Descent},
 pdfauthor={Filippo de Feo},
 pdfsubject={Anytime convergence rates for nonsmooth strongly convex optimization}}
\newtheorem{theorem}{Theorem}[section]
\theoremstyle{definition}
\newtheorem{definition}[theorem]{Definition}
\theoremstyle{plain}

\newtheorem{lemma}[theorem]{Lemma}
\newcommand{\E}{\mathbb E}
\numberwithin{equation}{section}

\title{Optimal Last-Iterate Rates for\\Strongly Convex Stochastic Gradient Descent}
\author{Filippo de Feo\thanks{Institut für Mathematik, Technische Universität Berlin. Email: defeo@math.tu-berlin.de}}
\date{22 December 2026}
\begin{document}
\makeatletter
\let\activeLink\hyper@link@
\let\activeURL\hyper@linkurl
\makeatother
\begin{NoHyper}
\maketitle
\vspace{-2\baselineskip}

\begin{abstract}
We study the optimal anytime convergence rate of the last iterate of
stochastic gradient descent for nonsmooth strongly convex functions with predetermined step sizes.
We prove that the optimal dimension-free anytime rate
is $(\log t)/t$ for both deterministic and stochastic subgradients.
\end{abstract}

\begin{small}
\tableofcontents
\end{small}

\section{Introduction}\label{sec:intro}

\subsection{Framework and main results}\label{sec:main}

In this article we study the optimal anytime convergence rate of the last
iterate of stochastic gradient descent (SGD) for nonsmooth strongly convex
functions.

We mainly follow the setting of~\cite{KS} (see also~\cite{JNN,SZ}).
Let $\mu,G>0$ and $d\in\mathbb N$. Let $X\subseteq\mathbb R^d$ be
nonempty, closed and convex.
Let $f:X\to\mathbb R$ be $\mu$-strongly convex and $G$-Lipschitz
continuous (Definition~\ref{def:convexity}); then $X$ has bounded diameter
(see Appendix~\ref{app:notation}).
Since $X$ is compact and
$f$ is continuous and strongly convex, $f$ has a unique minimizer
$x_*\in X$. Set $f_*:=f(x_*)$.

Fix a deterministic initial point $x_0\in X$ and a sequence of step sizes
$\eta=(\eta_j)_{j\geq1}\in[0,\infty)^{\mathbb N}$.
Let $g=(g_j)_{j\geq1}$ be a sequence of $\mathbb R^d$-valued random
variables on a probability space $(\Omega,\mathcal F,\mathbb P)$.
Consider the SGD algorithm
\begin{equation}\label{eq:iteration}
 x_j=\Pi_X(x_{j-1}-\eta_jg_j),\qquad \forall\,j\geq1,
\end{equation}
where $\Pi_X$ denotes the orthogonal projection onto $X$.
Set $\mathcal F_0:=\{\varnothing,\Omega\}$
and $\mathcal F_j:=\sigma(g_1,\ldots,g_j)$ for all $j\geq1$.
With $\partial_X f$ the subdifferential relative to $X$
(Definition~\ref{def:convexity}), we assume that the stochastic
subgradients satisfy, a.s.,
\begin{equation}\label{eq:oracle}
 \E[g_j\mid\mathcal F_{j-1}]\in\partial_X f(x_{j-1}),\qquad
 \E[|g_j|^2\mid\mathcal F_{j-1}]\leq G^2,\qquad \forall\,j\geq1.
\end{equation}

We denote by $\mathcal I_\eta^{\mathrm{sto}}$ the class of all
$(d,X,f,x_0,g)$ satisfying the preceding assumptions, allowing arbitrary
probability spaces. We denote by $\mathcal I^{\mathrm{det}}$ the class of
all $(d,X,f,x_0,s)$ with $d,X,f,x_0$ as above and $s:X\to\mathbb R^d$
a fixed Borel measurable map satisfying
\begin{equation}\label{eq:det-selection}
 s(x)\in\partial_X f(x),\qquad |s(x)|\leq G,\qquad \forall\,x\in X.
\end{equation}
In this case we take $g_j=s(x_{j-1})$ for all $j\geq1$.

We seek an \emph{anytime} bound on $\E[f(x_t)-f_*]$, valid for every
$t$ and all $(d,X,f,x_0,g)\in\mathcal I_\eta^{\mathrm{sto}}$ with the same $\eta$. For all $t\geq1$, we set
\begin{equation}\label{eq:gap}
\begin{aligned}
 \mathcal E_\eta^{\mathrm{sto}}(t;\mu,G)
 &:=\sup_{(d,X,f,x_0,g)\in\mathcal I_\eta^{\mathrm{sto}}}\E[f(x_t)-f_*],\\
 \mathcal E_\eta^{\mathrm{det}}(t;\mu,G)
 &:=\sup_{(d,X,f,x_0,s)\in\mathcal I^{\mathrm{det}}}(f(x_t)-f_*).
\end{aligned}
\end{equation}

In this setting we prove the optimal dimension-free rate (see Section~\ref{sec:proof}).
\begin{theorem}[Optimal rates]\label{thm:rate}
Let $\mu,G>0$.

\noindent\textup{(i)} There exists $c>0$ such that, for every $\eta\in[0,\infty)^{\mathbb N}$,
\[
 c\,\frac{\log t}{t}
 \leq \mathcal E_\eta^{\mathrm{det}}(t;\mu,G)
 \leq \mathcal E_\eta^{\mathrm{sto}}(t;\mu,G),
 \qquad \text{for infinitely many }t\geq2.
\]

\noindent\textup{(ii)} There exist $C>0$ and $\bar\eta\in[0,\infty)^{\mathbb N}$ such that
\[
 \mathcal E_{\bar\eta}^{\mathrm{det}}(t;\mu,G)
 \leq \mathcal E_{\bar\eta}^{\mathrm{sto}}(t;\mu,G)
 \leq C\,\frac{\log t}{t},
 \qquad \forall\,t\geq2.
\]
In particular, the optimal dimension-free anytime rate for the last
iterate is $(\log t)/t$ for both deterministic and
stochastic subgradients.
\end{theorem}

The upper bound follows from~\cite{SZ}; in Subsection~\ref{sec:upper}, we modify their proof
and improve the asymptotic leading constant in their upper bound from $17G^2/\mu$ to $G^2/\mu$.
Our main contribution is the matching lower bound for arbitrary
deterministic sequences of step sizes.

\subsection{Related works}\label{sec:related}

The question of whether the $(\log t)/t$ rate is optimal for the last
iterate of SGD on strongly convex functions was posed in~\cite{SZ}
(see also~\cite{RSS,Shamir}).
For the step sizes $\eta_j=1/(\mu j)$, the upper rate
$(\log t)/t$ in~\cite{SZ} was matched by a lower rate in~\cite{HLPR},
even for deterministic subgradients. The authors of~\cite{HLPR} further
asked whether there exists a sequence of step sizes for which the last
iterate achieves an anytime rate $o((\log t)/t)$.
For a fixed horizon $T$, the paper~\cite{JNN} proved that,
with a suitable choice of step sizes depending on $T$, the last iterate of SGD
achieves the optimal rate $1/T$ for strongly convex functions.
The authors conjectured that, without prior knowledge of $T$, no step-size sequence
can guarantee this rate. They further
conjectured that “every any-time algorithm would suffer from the extra
$\log T$ factor”.
A partial answer was obtained there, i.e.,
they proved that, for every sequence of positive step sizes,
there exists a strongly convex problem for which the $O(1/t)$ rate fails
either in expectation or almost surely.
For $\eta_j=2/(\mu(j+1))$, the authors of~\cite{LZ}
asked whether their bound $\E[f(x_t)-f_*]=O((\log t)/t)$ could be
improved to $O(1/t)$.
The paper~\cite{KS} proved that, for convex Lipschitz continuous functions,
the optimal anytime rate is of order $\sqrt{(\log t)/t}$, thereby confirming the first
conjecture in~\cite{JNN} in the convex Lipschitz setting.
For further analysis of the last iterate of SGD for strongly convex functions,
we refer to~[\citen{Dew,HLPR,HLR,JNN,LL,LZ}, \citen{MB}, \citen{RSS,SZ}].
For general convex functions, see~[\citen{BCC,BCCP,BCCPsharp,HLPR,HLR,JNN,KS,LL,LZ}, \citen{MB}, \citen{SZ}, \citen{ZG,Zhang}].
For further related contributions, we refer to~\cite{ABRW,HK,KoS,NS,PJ}.

Our Theorem~\ref{thm:rate} answers the above questions in the strongly convex case
by proving that $(\log t)/t$ is the optimal dimension-free anytime rate for
both deterministic and stochastic subgradients.

\paragraph{Outline.}
We prove Theorem~\ref{thm:rate} in Section~\ref{sec:proof}.
Appendix~\ref{app:notation} collects notation. Appendix~\ref{app:conditioning} compares different conditioning
conventions.

\section{Proof of Theorem~\ref*{thm:rate}}\label{sec:proof}

In this section we prove Theorem~\ref{thm:rate}.
Throughout this section, we fix $\mu,G>0$.

Setting $g_j:=s(x_{j-1})$, we have~\eqref{eq:oracle} by~\eqref{eq:det-selection},
since $g_j$ is $\mathcal F_{j-1}$-measurable. Thus
\begin{equation}\label{eq:det-le-sto}
 \mathcal E_\eta^{\mathrm{det}}(t;\mu,G)
 \leq\mathcal E_\eta^{\mathrm{sto}}(t;\mu,G),
 \qquad \forall\,t\geq1,\quad \forall\,\eta\in[0,\infty)^{\mathbb N}.
\end{equation}
Thus, it suffices to prove the deterministic lower bound and the stochastic
upper bound.

\subsection{Lower bound}\label{sec:lower}

In this subsection we prove Theorem~\ref{thm:rate}(i).
In view of~\eqref{eq:det-le-sto}, it is enough to prove that there exists $c>0$ such that, for every $\eta\in[0,\infty)^{\mathbb N}$,
\begin{equation}\label{eq:det-lower}
 \mathcal E_\eta^{\mathrm{det}}(t;\mu,G)\geq c\,\frac{\log t}{t},
 \qquad \text{for infinitely many }t\geq2.
\end{equation}
To this end, we prove that, for every $\eta\in[0,\infty)^{\mathbb N}$, there exists an infinite set
$T_\eta\subseteq\{2,3,\ldots\}$ with the following property.
For all $t\in T_\eta$ and $m\in\mathbb N$ with $1\leq m\leq t/2$, there exists
$(d,X,f,x_0,s)\in\mathcal I^{\mathrm{det}}$ satisfying $d\leq m+2$ and
\begin{equation}\label{eq:dimension}
 f(x_t)-f_*\geq\frac{c_0}{t}\sum_{k=1}^m\frac1k,
\end{equation}
where $c_0:=\mu a^2/12$ and $a:=G/(3\mu)$.
For $m=\lfloor t^{1/4}\rfloor\leq t/2$, we have
$
\sum_{k=1}^m \frac{1}{k}
 \geq \sum_{k=1}^m \int_k^{k+1}\frac{dx}{x}
 = \int_1^{m+1}\frac{dx}{x}
 = \log(m+1)
 \geq (\log t)/4$.
Thus~\eqref{eq:dimension} and $\mathcal E_\eta^{\mathrm{det}}(t;\mu,G)\geq f(x_t)-f_*$ give the lower bound in~\eqref{eq:det-lower}
with $c=c_0/4$.

Fix $\eta\in[0,\infty)^{\mathbb N}$.

\begingroup
\setlength{\abovedisplayskip}{6pt plus 2pt minus 2pt}
\setlength{\belowdisplayskip}{6pt plus 2pt minus 2pt}
\setlength{\belowdisplayshortskip}{4pt plus 2pt minus 2pt}
\paragraph{Outline of the proof.} We first show that either the lower bound~\eqref{eq:dimension}
holds for $d=1$ for infinitely many $t$, or there exist infinitely many $t$ for which the iterates $y_j$
of a suitable one-dimensional quadratic function satisfy~\eqref{eq:ratio}, where $A_k$ denotes
the relative decrease of $|y_j|$ over the last $k$ steps.
In the latter case, we use the iterates $y_j$ to construct an example in higher dimensions
satisfying the lower bound~\eqref{eq:dimension}.
In particular, in Step~2, we construct $f$ so that its restriction to the line
$\mathbb R e_0$ coincides with the one-dimensional quadratic function considered in Step~1 (see~\eqref{eq:separation}).
In Step~3, we construct $s$ and $x_j$ so that the component of $x_j$ along $e_0$
coincides with $y_j$ and the orthogonal component $v_t:=x_t-y_te_0$ of the last iterate
can be expressed in terms of the increments $A_k-A_{k-1}$ (see~\eqref{eq:last-iterate}).
Finally, in Step~4, we reduce the proof of~\eqref{eq:dimension} to estimating
$\langle b_{t+1},v_t\rangle$. By~\eqref{eq:active}, the inner products
$\langle b_{t+1},-b_{t-k+1}\rangle$ in the expansion obtained from~\eqref{eq:last-iterate}
equal $1/(4k)$ for $1\leq k\leq m$. Summation by parts and~\eqref{eq:ratio} then give the harmonic sum.\par

\paragraph{Step 1.} We first show that either the lower bound~\eqref{eq:dimension}
holds for $d=1$ for infinitely many $t$, or there exist infinitely many $t$
for which~\eqref{eq:ratio} holds.\par\noindent
For each $(d,X,f,x_0,s)=(1,[-a,a],f,x_0,s)\in\mathcal I^{\mathrm{det}}$,
let $(x_j)_{j\geq0}$ denote the iterates in~\eqref{eq:iteration}. Suppose that, for some
$(1,[-a,a],f,x_0,s)\in\mathcal I^{\mathrm{det}}$,
\[
 f(x_j)-f_*>\frac{c_0}{j}\sum_{k=1}^j\frac1k,
 \qquad \text{for infinitely many }j\geq2.
\]
Let $T_\eta$ be the set of all such $j$.
Since $\sum_{k=1}^m 1/k\leq\sum_{k=1}^t 1/k$ for $1\leq m\leq t/2$,
\eqref{eq:dimension} holds with $d=1$.

We may thus assume that, for every $(1,[-a,a],f,x_0,s)\in\mathcal I^{\mathrm{det}}$,
\begin{equation}\label{eq:scalar-bound}
 f(x_j)-f_*\leq\frac{c_0}{j}\sum_{k=1}^j\frac1k
 \leq\frac{c_0}{j}(1+\log j),\qquad \text{for all sufficiently large }j,
\end{equation}
where the second inequality in~\eqref{eq:scalar-bound} follows from
$\sum_{k=1}^j\frac1k\leq1+\int_1^j\frac{dx}{x}=1+\log j$. We now exploit the upper bound~\eqref{eq:scalar-bound}
to obtain the lower bound~\eqref{eq:ratio}. We proceed as follows.

\noindent\emph{(i) Vanishing step sizes.} We first prove that $\eta_j\xrightarrow{j\to\infty}0$.
\par\noindent Rescaling an example in~\cite[p.~47.3]{Shamir}, take $f(z):=\mu(z^2/2+a|z|)$,
$s(z):=f'(z)$ for $z\ne0$ and $s(0):=\mu a\in\partial f(0)=[-\mu a,\mu a]$.
Then $f$ is $\mu$-strongly convex, $f(0)=\min f=0$ and
$|g|\leq |s(z)|=\mu(|z|+a)\leq2\mu a\leq G$ for all $z\in[-a,a]$
and $g\in\partial f(z)$.
Let $z_j$ be the iterates starting at $z_0=a$.
By~\eqref{eq:scalar-bound} and $f_*=0$, we have $f(z_j)\xrightarrow{j\to\infty}0$.
As $\mu a|z_j|\leq f(z_j)$, it follows that $z_j\xrightarrow{j\to\infty}0$.
Thus $z_j\in(-a,a)$ for all sufficiently large $j$, so the projection
in~\eqref{eq:iteration} has no effect and
$z_j=\Pi_{[-a,a]}(z_{j-1}-\eta_j s(z_{j-1}))=z_{j-1}-\eta_j s(z_{j-1})$.
Hence
\[
 0\leq\eta_j
 =\frac{|z_j-z_{j-1}|}{|s(z_{j-1})|}
 =\frac{|z_j-z_{j-1}|}{\mu(|z_{j-1}|+a)}
 \leq\frac{|z_j-z_{j-1}|}{\mu a}
 \mathrel{\leq}\frac{|z_j|+|z_{j-1}|}{\mu a}
 \xrightarrow{j\to\infty}0.
\]

\noindent\emph{(ii) Proof of~\eqref{eq:ratio}.} We use a one-dimensional quadratic function to determine
an infinite set $T_\eta$ of times for which~\eqref{eq:ratio} holds.
\par\noindent Put $P_0:=1$ and consider polynomials
$P_j(b):=\prod_{\ell=1}^j(1-\mu b\eta_\ell)$ for $j\geq1$.
Notice that by definition we have
\begin{equation}\label{eq:product-recursion}
 P_j(b)=\prod_{\ell=1}^j(1-\mu b\eta_\ell)
 =(1-\mu b\eta_j)\prod_{\ell=1}^{j-1}(1-\mu b\eta_\ell)
 =(1-\mu b\eta_j)P_{j-1}(b).
\end{equation}
Let $\mathcal P:=\{0,P_0,P_1,\ldots\}$. Choose $\beta\in(\sqrt5/2,3/2)$
such that\footnote{Such a choice is possible since $\mathcal P$ is countable and each nonzero polynomial $P-Q$ has finitely many zeros, so that only countably many values of $\beta$ are excluded.} $P(\beta)\ne Q(\beta)$ for all distinct $P,Q\in\mathcal P$.
This choice ensures that $P_j(\beta)\ne0$ for all $j\geq0$.
We also use the property $P(\beta)\ne Q(\beta)$ for distinct $P,Q\in\mathcal P$ in Step~3(ii).
Since $\eta_j\xrightarrow{j\to\infty}0$, choose $J\geq1$ such that $0<1-\mu\beta\eta_j\leq1$ for all $j>J$.
For $j>J$, we have $|P_j(\beta)|=(1-\mu\beta\eta_j)|P_{j-1}(\beta)|\leq |P_{j-1}(\beta)|$.
Thus $1\leq\sup_{j\geq0}|P_j(\beta)|=\max_{0\leq j\leq J}|P_j(\beta)|<\infty$.

Let $f(z):=\mu\beta z^2/2$ and $s:=f'$. Then $f$ is $\mu$-strongly convex,
$f(0)=\min f=0$ and $|s(z)|\leq\mu\beta a\leq G$ on $[-a,a]$.
Starting at $y_0:=a/\sup_{j\geq0}|P_j(\beta)|$, we claim that
\[
 y_j=y_0P_j(\beta)
 =(1-\mu\beta\eta_j)y_0P_{j-1}(\beta)
 =(1-\mu\beta\eta_j)y_{j-1}\neq0,
 \qquad \forall\,j\geq1.
\]
We prove the identity $y_j=y_0P_j(\beta)$ by induction.
Since $P_0=1$, it holds for $j=0$. Suppose that $y_{j-1}=y_0P_{j-1}(\beta)$. Then
$|(1-\mu\beta\eta_j)y_{j-1}|=y_0|P_j(\beta)|\leq a$.
Thus the projection in~\eqref{eq:iteration} has no effect.
By the induction hypothesis and~\eqref{eq:product-recursion}, we obtain
\[
 y_j=\Pi_{[-a,a]}\big((1-\mu\beta\eta_j)y_{j-1}\big)
 =(1-\mu\beta\eta_j)y_{j-1}
 =(1-\mu\beta\eta_j)y_0P_{j-1}(\beta)
 =y_0P_j(\beta).
\]
This completes the induction.
Since $P_j(0)=1$, the choice of $\beta$ gives $P_j(\beta)\ne0$.

Put $\alpha:=\beta/3<1/2$. By~\eqref{eq:scalar-bound} and $f_*=0$,
we have $f(y_j)\leq c_0(1+\log j)/j$ for all sufficiently large $j$.
Since $f(y_j)=\mu\beta y_j^2/2$, we obtain
\[
 0<j^{2\alpha}y_j^2
 =\frac{2j^{2\alpha}}{\mu\beta}f(y_j)
 \mathrel{\leq}\frac{2j^{2\alpha}}{\mu\beta}\,\frac{c_0(1+\log j)}{j}
 \mathrel{=}\frac{2c_0(1+\log j)}{\mu\beta j^{1-2\alpha}}
 \xrightarrow{j\to\infty}0.
\]
Thus $j^\alpha|y_j|>0$ for all $j\geq1$ and $j^\alpha|y_j|\to0$ as $j\to\infty$.
Define the infinite set\footnote{Otherwise, for some $N\geq2J$, no $t>N$ belongs to $T_\eta$.
Hence $0<\min_{1\leq i\leq N}i^\alpha|y_i|=\min_{1\leq i\leq t}i^\alpha|y_i|
\leq {t^\alpha|y_t|\xrightarrow{t\to\infty}0}$, a contradiction.}
$T_\eta:=\{t\in\mathbb N:t\geq2J,\ t^\alpha|y_t|=\min_{1\leq i\leq t}i^\alpha|y_i|\}$.

Fix $t\in T_\eta$. For every integer $0\leq k\leq t/2$, we have $t-k\geq t/2\geq J$,
so $y_t/y_{t-k}={\prod_{\ell=t-k+1}^t(1-\mu\beta\eta_\ell)}>0$.
Moreover, by the definition of $T_\eta$, $t^\alpha|y_t|\leq(t-k)^\alpha|y_{t-k}|$.
By concavity, $x^\alpha\leq1+\alpha(x-1)$ for $x>0$, so that
$1-(1-k/t)^\alpha\geq\alpha k/t$. Hence, the relative decrease of $|y_j|$ over the last $k$ steps is
\begin{equation}\label{eq:ratio}
 A_k:=1-\frac{y_t}{y_{t-k}}
 =1-\frac{|y_t|}{|y_{t-k}|}
 \mathrel{\geq}1-\frac{(t-k)^\alpha}{t^\alpha}
 \mathrel{=}1-\left(1-\frac kt\right)^\alpha
 \geq\frac{\alpha k}{t}=\frac{\beta k}{3t}.
\end{equation}

\endgroup
\paragraph{Step 2.} Fix $t\in T_\eta$ and an integer $1\leq m\leq t/2$.
We construct a strongly convex objective $f$ satisfying~\eqref{eq:separation}
whose coefficient vectors $b_i$ satisfy~\eqref{eq:active}.
To this end, following~\cite{HLPR,HLR,LL}, we add a maximum of linear functions to the quadratic function
$x\mapsto\mu\beta|x|^2/2$ on $\mathbb R^{m+2}$.
We modify the construction by introducing an additional direction $e_0$ orthogonal to all $b_i$, which yields~\eqref{eq:separation}.

Set $n:=t-m+1$, $d:=m+2$, $B_d:=\{x\in\mathbb R^d:|x|\leq1\}$ and $X:=aB_d$.
Denote the coordinate vectors of $\mathbb R^d$ by $e_0,e_n,\ldots,e_t,e_{t+1}$
and put $k_j:=t-j+1$ for $n\leq j\leq t$. We set
$b_i:=0$ for $0\leq i<n$,
\mbox{$b_j:=e_j-\frac1{2k_j}\sum_{r=j+1}^{t+1}e_r$} for $n\leq j\leq t$
and $b_{t+1}:=\tfrac12e_{t+1}$.
We define the objective by
\[
 f(x):=\frac{\mu\beta}{2}|x|^2+\mu a\max_{0\leq i\leq t+1}\langle b_i,x\rangle,
 \qquad \forall\,x\in\mathbb R^d.
\]
Since $\langle b_i,e_0\rangle=0$ for all $i$, we have
\begin{equation}\label{eq:separation}
 f(ze_0+v)=\frac{\mu\beta}{2}z^2+f(v),\qquad \forall\,z\in\mathbb R,\quad \forall\,v\in e_0^\perp.
\end{equation}
Since the maximum of linear functions is convex and $\beta>1$, $f$ is $\mu$-strongly convex.
Moreover, $b_0=0$ gives $f(0)=\min f=0$.
For $0\leq i\leq t+1$, set $C_i:=\bigcap_{r=0}^{t+1}\{x\in\mathbb R^d:\langle b_i-b_r,x\rangle\geq0\}$.
Put $f_i(x):=\frac{\mu\beta}{2}|x|^2+\mu a\langle b_i,x\rangle$.
Then $f=\max_{0\leq i\leq t+1}f_i$ and
$I(x):=\{i:f_i(x)=f(x)\}=\{i:x\in C_i\}\ne\varnothing$.
By the max rule of subdifferential calculus~\cite{Beck}, we have
\begin{equation}\label{eq:subdiff}
 \begin{aligned}
 \partial f(x)
 &\mathrel{=}\operatorname{conv}\{\nabla f_i(x):i\in I(x)\}
 \mathrel{=}\operatorname{conv}\{\mu\beta x+\mu a b_i:i\in I(x)\}\\
 &=\mu\beta x+\mu a\operatorname{conv}\{b_i:i\in I(x)\}.
 \end{aligned}
\end{equation}
Since $|b_j|^2=1+k_j/(2k_j)^2=1+1/(4k_j)\leq5/4$ for $n\leq j\leq t$, we have
\[
 \begin{aligned}
 |g|&\mathrel{\leq}\max_{i\in I(x)}|\mu\beta x+\mu a b_i|
 \leq\mu\beta|x|+\mu a\max_{0\leq i\leq t+1}|b_i|\\
 &\leq\mu a(\beta+\sqrt5/2)\mathrel{\leq}3\mu a\mathrel{=}G,\qquad
 \forall\,x\in X,\quad \forall\,g\in\partial f(x).
 \end{aligned}
\]
For $x,y\in X$ and $g\in\partial f(x)$, we have $f(x)-f(y)\leq\langle g,x-y\rangle\leq G|x-y|$.
Thus $f$ is $G$-Lipschitz continuous on $X$.
We claim that
\begin{equation}\label{eq:active}
 -b_j\in C_i,\qquad \langle b_i,-b_j\rangle=\frac1{4k_j},
 \qquad \forall\,n\leq j<i\leq t+1.
\end{equation}
Indeed, for $n\leq j<i\leq t$, we have
$\langle b_i,-b_j\rangle=\frac1{2k_j}\sum_{r=j+1}^{t+1}\langle b_i,e_r\rangle
=\frac1{2k_j}(1-\frac{k_i}{2k_i})=\frac1{4k_j}$.
For $i=t+1$, we have $\langle b_{t+1},-b_j\rangle=\tfrac12\langle e_{t+1},-b_j\rangle=\tfrac12(1/(2k_j))=1/(4k_j)$.
For $n\leq i<j\leq t$, since $k_i>k_j$, we have
$\langle b_i,-b_j\rangle=\langle b_j,-b_i\rangle=\frac{1}{4k_i}<\frac{1}{4k_j}$.
The remaining values are $0$ for $i<n$ and $-|b_j|^2$ for $i=j$.
Thus $\max_{0\leq r\leq t+1}\langle b_r,-b_j\rangle=1/(4k_j)=\langle b_i,-b_j\rangle$
for all $i>j$, so that $-b_j\in C_i$.

\paragraph{Step 3.} We construct a subgradient selection $s$ such that the prescribed iterates $x_j$
satisfy~\eqref{eq:iteration} and establish the representation~\eqref{eq:last-iterate} for $v_t$.\par\noindent
Set $x_0:=y_0e_0$ and
\begin{equation}\label{eq:x-recursion}
 x_j:=(1-\mu\beta\eta_j)x_{j-1}-\mu a\eta_j b_j,
 \qquad \forall\,1\leq j\leq t.
\end{equation}
\emph{(i) Properties of $x_j$.} We first prove that
\begin{equation}\label{eq:iterate-membership}
 x_j\in X\cap\bigcap_{i=j+1}^{t+1}C_i,\qquad \forall\,0\leq j\leq t.
\end{equation}
Since $\langle b_i,e_0\rangle=0$ for all $i$ and $x_0=y_0e_0$, induction gives
\begin{equation}\label{eq:first-coordinate}
 \langle x_j,e_0\rangle=(1-\mu\beta\eta_j)\langle x_{j-1},e_0\rangle=y_j,
 \qquad \forall\,1\leq j\leq t.
\end{equation}
Since $b_\ell=0$ for $1\leq\ell<n$, we have
\begin{equation}\label{eq:initial-iterates}
 x_j=y_je_0,\qquad \forall\,0\leq j<n.
\end{equation}
Thus $|x_j|=|y_j|\leq a$ and $\langle b_i-b_r,x_j\rangle=0$ for all $i,r$,
so $x_j\in X\cap\bigcap_{i=0}^{t+1}C_i$.

For $n-1\leq j\leq t$, put $w_j:=y_t/y_j=1-A_{t-j}$.
Since $n-1=t-m\geq t/2\geq J$, we have
$0<w_{j-1}=(y_j/y_{j-1})w_j=(1-\mu\beta\eta_j)w_j\leq w_j$ for $n\leq j\leq t$.
Thus $w_j-w_{j-1}=\mu\beta\eta_jw_j$. Multiplying~\eqref{eq:x-recursion} by $w_j$, we obtain
$w_jx_j-w_{j-1}x_{j-1}=-\mu a\eta_jw_jb_j
 =-\frac a\beta(w_j-w_{j-1})b_j$.
Summing from $\ell=n$ to $\ell=j$ gives
\begin{equation}\label{eq:convex-combination}
 \begin{aligned}
 w_jx_j
 &\mathrel{=}w_{n-1}x_{n-1}
 +\sum_{\ell=n}^j(w_\ell x_\ell-w_{\ell-1}x_{\ell-1})\\
 &\mathrel{=}w_{n-1}x_{n-1}
 -\mu a\sum_{\ell=n}^j\eta_\ell w_\ell b_\ell
 \mathrel{=}w_{n-1}x_{n-1}
 -\mu a\sum_{\ell=n}^j\frac{w_\ell-w_{\ell-1}}{\mu\beta}\,b_\ell\\
 &=w_{n-1}x_{n-1}
 +\sum_{\ell=n}^j(w_\ell-w_{\ell-1})\left(-\frac{a b_\ell}{\beta}\right),
 \quad \forall\,n\leq j\leq t.
 \end{aligned}
\end{equation}
By~\eqref{eq:initial-iterates}, we have $w_{n-1}x_{n-1}=(y_t/y_{n-1})y_{n-1}e_0=y_te_0$.
Setting $j=t$ in~\eqref{eq:convex-combination} and using $w_t=1$, we obtain
\begin{equation}\label{eq:last-iterate}
 \begin{aligned}
 v_t:=x_t-y_te_0
 &=x_t-w_{n-1}x_{n-1}
 =\sum_{j=n}^t(w_j-w_{j-1})\left(-\frac{ab_j}{\beta}\right)\\
 &=\sum_{j=n}^t(A_{t-j+1}-A_{t-j})\left(-\frac{ab_j}{\beta}\right)
 =\sum_{k=1}^m(A_k-A_{k-1})\left(-\frac{ab_{t-k+1}}{\beta}\right),
 \end{aligned}
\end{equation}
where we used $w_j=1-A_{t-j}$ in the penultimate equality.
Fix $n\leq j<i\leq t+1$. We have $x_{n-1}\in X\cap C_i$.
For $n\leq\ell\leq j$, \eqref{eq:active} gives $-b_\ell\in C_i$.
Since $C_i$ is a closed convex cone and $|b_\ell|\leq\sqrt5/2<\beta$,
we have $-a b_\ell/\beta\in C_i$ and $|-a b_\ell/\beta|=a|b_\ell|/\beta<a$, so $-a b_\ell/\beta\in X\cap C_i$.
Since $w_{n-1}>0$, $w_\ell-w_{\ell-1}\geq0$ for $n\leq\ell\leq j$
and $w_{n-1}+\sum_{\ell=n}^j(w_\ell-w_{\ell-1})=w_j$,
dividing~\eqref{eq:convex-combination} by $w_j$ gives $x_j\in X\cap C_i$ by convexity.

\emph{(ii) Construction of $s(x)$.} We next construct a Borel measurable selection
$s:X\to\mathbb R^d$ such that~\eqref{eq:det-selection} holds
and $s(x_{j-1})=\mu\beta x_{j-1}+\mu a b_j$ whenever $1\leq j\leq t$ and $\eta_j>0$.
We adapt the construction in~\cite{LL} by using the iterates $y_j$ from Step~1
as an additional coordinate of $x_j$ to ensure that the points $x_{j-1}$
with $\eta_j>0$ are pairwise distinct.
Put $D:=\{x_{j-1}:1\leq j\leq t,\ \eta_j>0\}$.
For $1\leq r<j\leq t$ with $\eta_r>0$, we have
\mbox{$\deg P_{j-1}-\deg P_{r-1}=\#\{\ell:r\leq\ell<j,\ \eta_\ell>0\}\geq1$.}
Hence $P_{j-1}\ne P_{r-1}$, so the choice of $\beta$ in Step~1 gives
$P_{j-1}(\beta)\ne P_{r-1}(\beta)$. It follows that
$\langle x_{r-1}-x_{j-1},e_0\rangle=y_{r-1}-y_{j-1}=y_0(P_{r-1}(\beta)-P_{j-1}(\beta))\ne0$.
Adapting the ideas in~\cite{HLR}, we may therefore define
\[
 s(x):=\mu\beta x+\mu a b_{i(x)},\qquad
 i(x):=\begin{cases}
 j,&x=x_{j-1},\quad 1\leq j\leq t,\quad\eta_j>0,\\
 \min I(x),&x\in X\setminus D.
  \end{cases}
\]
For each $r$, $\{x\in X\setminus D:i(x)=r\}
 =(X\setminus D)\cap(C_r\setminus\bigcup_{q<r}C_q)$ is Borel.
Since $D$ is finite, $i$ and $s$ are Borel measurable.
By~\eqref{eq:iterate-membership}, $x_{j-1}\in C_j$, so we have $x\in C_{i(x)}$ for all $x\in X$.
By~\eqref{eq:subdiff}, $s(x)\in\partial f(x)\subseteq\partial_X(f|_X)(x)$ and $|s(x)|\leq G$
by Step~2.

\emph{(iii) Verification of~\eqref{eq:iteration}.} By (ii), $\eta_j b_{i(x_{j-1})}=\eta_j b_j$ even if $\eta_j=0$. Hence
\[
 \begin{aligned}
 \Pi_X(x_{j-1}-\eta_j s(x_{j-1}))
 &\mathrel{=}\Pi_X\big(x_{j-1}-\eta_j(\mu\beta x_{j-1}+\mu a b_{i(x_{j-1})})\big)\\
 &=\Pi_X\big((1-\mu\beta\eta_j)x_{j-1}-\mu a\eta_j b_j\big)
 =\Pi_X(x_j)=x_j,\quad \forall\,1\leq j\leq t,
 \end{aligned}
\]
where the last equality follows from~\eqref{eq:iterate-membership}.

\paragraph{Step 4.} We combine~\eqref{eq:ratio}, \eqref{eq:separation}, \eqref{eq:active} and~\eqref{eq:last-iterate}
to obtain the lower bound~\eqref{eq:dimension}.\par\noindent
By~\eqref{eq:first-coordinate}, $\langle x_t,e_0\rangle=y_t$, so $v_t\in e_0^\perp$.
Further, as in~\cite{HLR,LL}, we can use the last linear term to bound $f(v_t)$ from below.
By~\eqref{eq:separation} and $f_*=0$, we obtain
\[
\begin{aligned}
 f(x_t)-f_*
 &=\frac{\mu\beta}{2}y_t^2+f(v_t)
 \geq f(v_t)\geq\mu a\langle b_{t+1},v_t\rangle
 =\frac{\mu a^2}{\beta}\sum_{k=1}^m(A_k-A_{k-1})\langle b_{t+1},-b_{t-k+1}\rangle\\
 &=\frac{\mu a^2}{4\beta}\sum_{k=1}^m\frac{A_k-A_{k-1}}k
 =\frac{\mu a^2}{4\beta}\left(\frac{A_m}{m}
 +\sum_{k=1}^{m-1}A_k\left(\frac1k-\frac1{k+1}\right)\right)\\
 &=\frac{\mu a^2}{4\beta}\left(\frac{A_m}{m}+\sum_{k=1}^{m-1}\frac{A_k}{k(k+1)}\right)\\
 &\geq\frac{\mu a^2}{4\beta}\left(\frac{\beta}{3t}
 +\sum_{k=1}^{m-1}\frac{1}{k(k+1)}\frac{\beta k}{3t}\right)
 =\frac{\mu a^2}{12t}\left(1+\sum_{k=1}^{m-1}\frac1{k+1}\right)
 =\frac{c_0}{t}\sum_{k=1}^m\frac1k,
\end{aligned}
\]
where we used~\eqref{eq:last-iterate} in the second equality,
\eqref{eq:active} with $i=t+1$ and $j=t-k+1$ in the third,
summation by parts\footnote{Recall Abel's summation by parts formula
$\sum_{k=1}^m(A_k-A_{k-1})B_k=A_mB_m-A_0B_1+\sum_{k=1}^{m-1}A_k(B_k-B_{k+1})$.
Here we take $B_k=1/k$ for $1\leq k\leq m$.}
with $A_0=0$ in the fourth equality,
$\frac1k-\frac1{k+1}=\frac1{k(k+1)}$ in the fifth,
and~\eqref{eq:ratio} in the last inequality.\footnote{We pass from the third to the fourth equality
to express the sum as a linear combination of $A_1,\ldots,A_m$ with positive coefficients,
so that we can apply~\eqref{eq:ratio} to each term.}
Thus $(m+2,X,f|_X,x_0,s)\in\mathcal I^{\mathrm{det}}$ satisfies~\eqref{eq:dimension}.
This concludes the proof of~\eqref{eq:det-lower}.

\begingroup
\setlength{\abovedisplayskip}{3pt}
\setlength{\belowdisplayskip}{3pt}
\setlength{\abovedisplayshortskip}{2pt}
\setlength{\belowdisplayshortskip}{3pt}
\setlength{\jot}{0pt}
\subsection{Upper bound}\label{sec:upper}

In this subsection we prove Theorem~\ref{thm:rate}(ii).
In view of~\eqref{eq:det-le-sto}, it is enough to establish the stochastic upper bound.
Set $\bar\eta_j:=1/(\mu j)$ for all $j\geq1$. We prove that
\begin{equation}\label{eq:upper}
 \mathcal E_{\bar\eta}^{\mathrm{sto}}(t;\mu,G)
 \leq\frac{G^2(\frac32+\log t)}{\mu(t+1)},\qquad \forall\,t\geq2.
\end{equation}
We modify the proof of~\cite{SZ} to improve the asymptotic leading constant
in their upper bound from $17G^2/\mu$ to $G^2/\mu$.

Fix $(d,X,f,x_0,g)\in\mathcal I_{\bar\eta}^{\mathrm{sto}}$. Let $i\geq0$ and let $y$ be an
$X$-valued $\mathcal F_i$-measurable random variable.
Applying~\eqref{eq:strong} at $x_i$ with the subgradient
$\E[g_{i+1}\mid\mathcal F_i]$ from~\eqref{eq:oracle}
and taking expectations, we obtain
\[
\begin{aligned}
 \E[f(x_i)-f(y)]
 &\leq\E\langle g_{i+1},x_i-y\rangle-\frac{\mu}{2}\E|x_i-y|^2\\
 &=\frac{1}{2\bar\eta_{i+1}}\E\big[|x_i-y|^2-|x_i-\bar\eta_{i+1}g_{i+1}-y|^2\big]
 +\frac{\bar\eta_{i+1}}{2}\E|g_{i+1}|^2-\frac{\mu}{2}\E|x_i-y|^2\\
 &=\frac{\mu(i+1)}{2}\E\big[|x_i-y|^2-|x_i-\bar\eta_{i+1}g_{i+1}-y|^2\big]
 +\frac{\E|g_{i+1}|^2}{2\mu(i+1)}-\frac{\mu}{2}\E|x_i-y|^2\\
 &=\frac{\mu}{2}\E\big[i|x_i-y|^2-(i+1)|x_i-\bar\eta_{i+1}g_{i+1}-y|^2\big]
 +\frac{\E|g_{i+1}|^2}{2\mu(i+1)}\\
 &\leq\frac{\mu}{2}\E\big[i|x_i-y|^2-(i+1)|\Pi_X(x_i-\bar\eta_{i+1}g_{i+1})-\Pi_X(y)|^2\big]
 +\frac{\E|g_{i+1}|^2}{2\mu(i+1)}\\
 &\leq\frac{\mu}{2}\E\big[i|x_i-y|^2-(i+1)|x_{i+1}-y|^2\big]
 +\frac{G^2}{2\mu(i+1)}.
\end{aligned}
\]
In the first equality, we expanded the square $|x_i-y-\bar\eta_{i+1}g_{i+1}|^2$, and in the second we used $\bar\eta_{i+1}=1/(\mu(i+1))$.
In the third equality, we exploit strong convexity as in~\cite[proof of Lemma~E.1]{HLPR}.
In the last two inequalities, we used $|\Pi_X(z)-\Pi_X(y)|\leq|z-y|$ for all $z\in\mathbb R^d$, $\Pi_X(y)=y$ (as $y$ is $X$-valued) and~\eqref{eq:oracle}.

Fix $t\geq1$ and, for $0\leq r\leq t$, set
$S_r:=\frac{1}{t-r+1}\sum_{i=r}^t(\E f(x_i)-\frac{G^2}{2\mu(i+1)})$.
Let $y$ be an $X$-valued $\mathcal F_r$-measurable random variable.
Since $\mathcal F_r\subseteq\mathcal F_i$ for $i\geq r$, we sum the estimate for
$\E[f(x_i)-f(y)]$ from $i=r$ to $t$ to obtain
\[
\begin{aligned}
 S_r-\E f(y)
 &=\frac{1}{t-r+1}\sum_{i=r}^t\left(\E[f(x_i)-f(y)]-\frac{G^2}{2\mu(i+1)}\right)\\
 &\leq\frac{\mu}{2(t-r+1)}\E\sum_{i=r}^t\big[i|x_i-y|^2-(i+1)|x_{i+1}-y|^2\big]\\
 &=\frac{\mu}{2(t-r+1)}\E\big[r|x_r-y|^2-(t+1)|x_{t+1}-y|^2\big].
\end{aligned}
\]
Taking $r=0$ and $y=x_*$ gives $S_0\leq f_*$. Taking $y=x_r$ gives
$S_r\leq\E f(x_r)$.
Since $S_0\leq f_*$ and $S_t=\E f(x_t)-G^2/(2\mu(t+1))$, it suffices to estimate $S_t-S_0$.
To this end, we estimate $S_{r+1}-S_r$ for $0\leq r<t$.
By definition of $S_r$, we have
$(t-r+1)S_r=\E f(x_r)-G^2/(2\mu(r+1))+(t-r)S_{r+1}$.
Rearranging gives $(t-r)(S_{r+1}-S_r)=S_r-\E f(x_r)+G^2/(2\mu(r+1))$.
Dividing by $t-r$, we obtain
\[
\begin{aligned}
 S_{r+1}-S_r
 &=\frac{S_r-\E f(x_r)}{t-r}+\frac{G^2}{2\mu(r+1)(t-r)}\\
 &\leq\frac{G^2}{2\mu(r+1)(t-r)}
 =\frac{G^2}{2\mu(t+1)}\left(\frac1{r+1}+\frac1{t-r}\right),
\end{aligned}
\]
where we used $S_r\leq\E f(x_r)$.
Since $S_0\leq f_*$, summing over $0\leq r<t$, we obtain
\[
\begin{aligned}
 \E[f(x_t)-f_*]
 &=S_t-f_*+\frac{G^2}{2\mu(t+1)}
 \leq S_t-S_0+\frac{G^2}{2\mu(t+1)}
 =\sum_{r=0}^{t-1}(S_{r+1}-S_r)+\frac{G^2}{2\mu(t+1)}\\
 &\leq\frac{G^2}{2\mu(t+1)}
 \left(1+\sum_{r=0}^{t-1}\left(\frac1{r+1}+\frac1{t-r}\right)\right)
 =\frac{G^2}{\mu(t+1)}\left(\frac12+\sum_{j=1}^t\frac1j\right),
\end{aligned}
\]
where we used $\sum_{r=0}^{t-1}\frac1{r+1}=\sum_{r=0}^{t-1}\frac1{t-r}=\sum_{j=1}^t\frac1j$.
For $t\geq2$, we have $\frac12+\sum_{j=1}^t\frac1j\leq\frac32+\log t$.
Thus \eqref{eq:upper} follows by taking the supremum.\hfill\qedsymbol

\endgroup

\appendix

\section{Notation}\label{app:notation}

\begin{definition}[Subgradients and strong convexity]\label{def:convexity}
Let $X\subseteq\mathbb R^d$ be convex, $f:X\to\mathbb R$ convex and $x\in X$.
We define the subdifferential of $f$ at $x$ relative to $X$ by
\[
 \partial_X f(x):=\{z\in\mathbb R^d:
 f(y)\geq f(x)+\langle z,y-x\rangle,\quad \forall\,y\in X\}.
\]
If $X=\mathbb R^d$, we write $\partial f(x)$. For $\mu,G>0$, we say
that $f$ is $\mu$-strongly convex if $f-\mu|\cdot|^2/2$ is convex on $X$,
and $G$-Lipschitz continuous if $|f(x)-f(y)|\leq G|x-y|$ for all $x,y\in X$.
\end{definition}

Suppose that $f$ is $\mu$-strongly convex and $G$-Lipschitz continuous on $X$.
Taking $\lambda=1/2$ in the convexity inequality for $f-\mu|\cdot|^2/2$ and using
Lipschitz continuity, we obtain, for all $x,y\in X$,
\[
 \frac{\mu}{8}|x-y|^2
 \leq \frac{f(x)+f(y)}2-f\left(\frac{x+y}2\right)
 \leq \frac G2|x-y|.
\]
Thus $\operatorname{diam}X\leq 4G/\mu$.

If $f:\mathbb R^d\to\mathbb R$ is convex on $\mathbb R^d$, then
$\partial f(x)\subseteq\partial_X(f|_X)(x)$ for all $x\in X$.
For $\mu$-strongly convex $f$ on $X$, we have
\begin{equation}\label{eq:strong}
 f(y)\geq f(x)+\langle z,y-x\rangle+\frac{\mu}{2}|y-x|^2,
 \qquad \forall\,x,y\in X,\quad \forall\,z\in\partial_X f(x).
\end{equation}
Indeed, for $0<s<1$, the subgradient inequality at $x$ and strong
convexity give
\[
 f(x)+s\langle z,y-x\rangle\leq f((1-s)x+sy)
 \leq (1-s)f(x)+sf(y)-\frac{\mu}{2}s(1-s)|y-x|^2.
\]
Subtracting $f(x)$, dividing by $s$ and letting $s\downarrow0$
gives~\eqref{eq:strong}.

\section{Conditioning}\label{app:conditioning}

Fix $\mu,G,X,f,x_0,\eta$ as in Subsection~\ref{sec:main}.
\begin{lemma}[Equivalence of conditioning conventions]\label{lem:conditioning}
Let $(\nu_j)_{j\geq0}$ be a sequence of probability measures on $X$.
The following assertions are equivalent.

\noindent\textup{(i)} There exists $(g_j)_{j\geq1}$ satisfying~\eqref{eq:oracle}
such that the $x_j$ in~\eqref{eq:iteration} satisfy $\mathcal L(x_j)=\nu_j$
for all $j\geq0$.

\noindent\textup{(ii)} The same assertion holds with $\sigma(x_{j-1})$ in place
of $\mathcal F_{j-1}$ in~\eqref{eq:oracle}.
\end{lemma}

\begin{proof}
\textup{(i)} $\Rightarrow$ \textup{(ii)}. Let $(g_j)_{j\geq1}$ be as in \textup{(i)}
and fix $j\geq1$.
By~\eqref{eq:iteration}, $\sigma(x_{j-1})\subseteq\mathcal F_{j-1}$.
Fix $y\in X$. By~\eqref{eq:oracle} and Definition~\ref{def:convexity}, a.s.,
$f(y)\geq f(x_{j-1})+\langle \E[g_j\mid\mathcal F_{j-1}],y-x_{j-1}\rangle$.
Since $f(x_{j-1})$ and $y-x_{j-1}$ are $\sigma(x_{j-1})$-measurable,
conditioning on $x_{j-1}$ and applying the tower property give, a.s.,
\[
 f(y)\geq f(x_{j-1})+
 \big\langle \E\big[\E[g_j\mid\mathcal F_{j-1}]\mid x_{j-1}\big],y-x_{j-1}\big\rangle
 =f(x_{j-1})+\langle \E[g_j\mid x_{j-1}],y-x_{j-1}\rangle.
\]
Similarly, by the tower property and~\eqref{eq:oracle}, a.s.,
\[
 \E[|g_j|^2\mid x_{j-1}]
 =\E\big[\E[|g_j|^2\mid\mathcal F_{j-1}]\mid x_{j-1}\big]\leq G^2.
\]
The subgradient inequality for $\E[g_j\mid x_{j-1}]$ holds a.s.\ simultaneously for all $y$ in a countable
dense subset of $X$, hence for all $y\in X$ by continuity in $y$. Thus
$\E[g_j\mid x_{j-1}]\in\partial_X f(x_{j-1})$ a.s.

\textup{(ii)} $\Rightarrow$ \textup{(i)}. Let $(g_j)_{j\geq1}$ and $(x_j)_{j\geq0}$ be as in \textup{(ii)}.
By the Derman--Strauch lemma~\cite{Piu}, there exists a sequence $(\widehat g_j)_{j\geq1}$ whose iterates $\widehat x_j$ in~\eqref{eq:iteration}, with $\widehat x_0=x_0$, satisfy
$\mathcal L(\widehat x_{j-1},\widehat g_j)=\mathcal L(x_{j-1},g_j)$ for all $j\geq1$.
Taking first marginals at $j+1$ gives $\mathcal L(\widehat x_j)=\nu_j$ for all $j\geq0$.
The conditional law of $\widehat g_j$ given $\widehat{\mathcal F}_{j-1}:=\sigma(\widehat g_i:1\leq i<j)$ depends only on $\widehat x_{j-1}$. Hence, by equality of the joint laws and \textup{(ii)}, a.s.,
\[
\E[\widehat g_j\mid\widehat{\mathcal F}_{j-1}]
 =\E[\widehat g_j\mid\widehat x_{j-1}]\in\partial_X f(\widehat x_{j-1}),\qquad
 \E[|\widehat g_j|^2\mid\widehat{\mathcal F}_{j-1}]
 =\E[|\widehat g_j|^2\mid\widehat x_{j-1}]\leq G^2.
\qedhere
\]
\end{proof}

\paragraph{AI declaration.}
The author used ChatGPT (OpenAI) to obtain the mathematical results.
Throughout the project, the author has reviewed and revised all the
AI-generated material. The author takes full responsibility for the
content of the manuscript.

\end{NoHyper}

\begin{thebibliography}{99}
\small\raggedright
\setlength{\itemsep}{5pt}
\setlength{\parskip}{0pt}

\bibitem{ABRW}
A.~Agarwal, P.~L.~Bartlett, P.~Ravikumar and M.~J.~Wainwright.
{\makeatletter
\let\hyper@link@\activeLink
\let\hyper@linkurl\activeURL
\makeatother
\href{https://doi.org/10.1109/TIT.2011.2182178}{Information-theoretic lower bounds on the oracle complexity of stochastic convex optimization}.}
\emph{IEEE Transactions on Information Theory}, 58(5), 3235--3249, 2012.

\bibitem{Beck}
A.~Beck.
\emph{First-Order Methods in Optimization}.
SIAM, Philadelphia, 2017.

\bibitem{BCC}
G.~Beretta, T.~Cesari and R.~Colomboni.
The last iterate of the projected stochastic subgradient method pays a logarithm, even in dimension one.
\href{https://arxiv.org/abs/2610.30143}{arXiv:2610.30143}, 2026.

\bibitem{BCCP}
G.~Beretta, T.~Cesari, R.~Colomboni and A.~Paudice.
New bounds for the last iterate of the stochastic subgradient method.
\href{https://arxiv.org/abs/2606.24879v1}{arXiv:2606.24879v1}, 2026.

\bibitem{BCCPsharp}
G.~Beretta, T.~Cesari, R.~Colomboni and A.~Paudice.
Sharp last-iterate bounds for the stochastic subgradient method.
\href{https://arxiv.org/abs/2611.27922}{arXiv:2611.27922}, 2026.

\bibitem{Dew}
P.~Dewasurendra.
Anytime last iterates in fixed dimension.
Zenodo preprint, \href{https://doi.org/10.5281/zenodo.22063038}{doi:10.5281/zenodo.22063038}, 2026.

\bibitem{HLPR}
N.~J.~A. Harvey, C.~Liaw, Y.~Plan and S.~Randhawa.
\href{https://proceedings.mlr.press/v99/harvey19a.html}{Tight analyses for non-smooth stochastic gradient descent}.
In \emph{Proceedings of the 32nd Annual Conference on Learning Theory},
Proceedings of Machine Learning Research, 99, 1579--1613, 2019.

\bibitem{HLR}
N.~J.~A. Harvey, C.~Liaw and S.~Randhawa.
\href{https://doi.org/10.5802/ojmo.31}{Tight analyses for subgradient descent I: Lower bounds}.
\emph{Open Journal of Mathematical Optimization}, 5, article~4, 1--17, 2024.

\bibitem{HK}
E.~Hazan and S.~Kale.
\href{https://www.jmlr.org/papers/v15/hazan14a.html}{Beyond the regret minimization barrier: Optimal algorithms for stochastic strongly-convex optimization}.
\emph{Journal of Machine Learning Research}, 15(71), 2489--2512, 2014.

\bibitem{JNN}
P.~Jain, D.~M. Nagaraj and P.~Netrapalli.
\href{https://doi.org/10.1137/19M128908X}{Making the last iterate of SGD information theoretically optimal}.
\emph{SIAM Journal on Optimization}, 31(2), 1108--1130, 2021.

\bibitem{KoS}
T.~Koren and S.~Segal.
\href{https://proceedings.mlr.press/v125/koren20a.html}{Open problem: Tight convergence of SGD in constant dimension}.
In \emph{Proceedings of the 33rd Conference on Learning Theory},
Proceedings of Machine Learning Research, 125, 3847--3851, 2020.

\bibitem{KS}
G.~Kornowski and O.~Shamir.
Gradient descent's last iterate is often (slightly) suboptimal.
\href{https://arxiv.org/abs/2604.13870v3}{arXiv:2604.13870v3}, 2026.

\bibitem{LL}
D.~Liu and Z.~Lu.
The convergence rate of SGD's final iterate: Analysis on dimension dependence.
\href{https://arxiv.org/abs/2106.14588v1}{arXiv:2106.14588v1}, 2021.

\bibitem{LZ}
Z.~Liu and Z.~Zhou.
\href{https://proceedings.iclr.cc/paper_files/paper/2024/file/b1239ceb879da48b4bac7aa91ea53162-Paper-Conference.pdf}{Revisiting the last-iterate convergence of stochastic gradient methods}.
In \emph{The Twelfth International Conference on Learning Representations},
2024.

\bibitem{MB}
E.~Moulines and F.~Bach.
\href{https://proceedings.neurips.cc/paper/2011/file/40008b9a5380fcacce3976bf7c08af5b-Paper.pdf}{Non-asymptotic analysis of stochastic approximation algorithms for machine learning}.
In \emph{Advances in Neural Information Processing Systems}, 24, 2011.

\bibitem{NS}
Y.~Nesterov and V.~Shikhman.
\href{https://doi.org/10.1007/s10957-014-0677-5}{Quasi-monotone subgradient methods for nonsmooth convex minimization}.
\emph{Journal of Optimization Theory and Applications}, 165(3), 917--940, 2015.

\bibitem{Piu}
A.~B.~Piunovskii.
\href{https://doi.org/10.1070/RM1998V053N06ABEH000090}{Controlled random sequences: methods of convex analysis and problems with functional constraints}.
\emph{Russian Mathematical Surveys}, 53(6), 1233--1293, 1998.

\bibitem{PJ}
B.~T.~Polyak and A.~B.~Juditsky.
\href{https://doi.org/10.1137/0330046}{Acceleration of stochastic approximation by averaging}.
\emph{SIAM Journal on Control and Optimization}, 30(4), 838--855, 1992.

\bibitem{RSS}
A.~Rakhlin, O.~Shamir and K.~Sridharan.
\href{https://icml.cc/2012/papers/261.pdf}{Making gradient descent optimal for strongly convex stochastic optimization}.
In \emph{Proceedings of the 29th International Conference on Machine Learning}, 2012.

\bibitem{Shamir}
O.~Shamir.
\href{https://proceedings.mlr.press/v23/shamir12.html}{Open problem: Is averaging needed for strongly convex stochastic gradient descent?}
In \emph{Proceedings of the 25th Annual Conference on Learning Theory},
Proceedings of Machine Learning Research, 23, 47.1--47.3, 2012.

\bibitem{SZ}
O.~Shamir and T.~Zhang.
\href{https://proceedings.mlr.press/v28/shamir13.html}{Stochastic gradient descent for non-smooth optimization: Convergence results and optimal averaging schemes}.
In \emph{Proceedings of the 30th International Conference on Machine Learning},
Proceedings of Machine Learning Research, 28(1), 71--79, 2013.

\bibitem{ZG}
M.~Zamani and F.~Glineur.
\href{https://doi.org/10.1137/24M1717762}{Exact convergence rate of the last iterate in subgradient methods}.
\emph{SIAM Journal on Optimization}, 35(3), 2182--2201, 2025.

\bibitem{Zhang}
T.~Zhang.
\href{https://doi.org/10.1145/1015330.1015332}{Solving large scale linear prediction problems using stochastic gradient descent algorithms}.
In \emph{Proceedings of the 21st International Conference on Machine Learning}, 2004.

\end{thebibliography}
\end{document}